\documentclass[11pt,letterpaper]{article}
\usepackage[T1]{fontenc}
\usepackage{lmodern}
\usepackage[margin=1in]{geometry}
\usepackage{amsmath,amssymb,amsthm,enumitem,xcolor}
\usepackage{setspace,needspace,microtype}
\usepackage[hidelinks,bookmarksnumbered,hypertexnames=false]{hyperref}
\hypersetup{pdftitle={Anti-Ramsey numbers and stability for matchings in uniform hypergraphs},
            pdfauthor={Shuchao Li and Haojie Zheng}}

\newif\ifshowrevisions
\showrevisionsfalse
\definecolor{revisionblue}{HTML}{0030B0}
\newcommand{\revisioncolor}{\ifshowrevisions\color{revisionblue}\fi}

\newtheorem{theorem}{Theorem}[section]
\newtheorem{lemma}{Lemma}[section]
\newtheorem{corollary}{Corollary}[section]
\newtheorem{conjecture}{Conjecture}[section]
\newtheorem{claim}{Claim}
\DeclareMathOperator{\ar}{ar}
\DeclareMathOperator{\ex}{ex}
\newcommand{\HH}{H^r_{n,s}}
\newcommand{\DD}{D^r_{n,s}}
\newcommand{\Kn}{K_n^r}
\newcommand{\dn}{\binom{n-1}{r-1}}
\newcommand{\cn}{\binom{n-2}{r-2}}
\newcommand{\eps}{\varepsilon}
\newcommand{\cdiff}{\mathbin{\triangle}}
\allowdisplaybreaks
\setlist[enumerate]{topsep=4pt,itemsep=3pt,parsep=0pt}
\setlist[itemize]{topsep=3pt,itemsep=2pt,parsep=0pt}
\hypersetup{
    colorlinks=true,
    linkcolor=blue,
    citecolor=red,
    urlcolor=magenta,
}

\title{\bfseries Anti-Ramsey numbers and stability for matchings\\ in uniform hypergraphs\thanks{E-mail addresses: \ \texttt{lscmath@ccnu.edu.cn} (S.~Li),
  \texttt{zhj9536@126.com} (H.~Zheng).}}
\author{Shuchao Li and Haojie Zheng\\[7pt]
  \normalsize School of Mathematics and Statistics, and Hubei Key Lab--Math.\ Sci.,\\
  \normalsize Central China Normal University, Wuhan 430079, China}
  
\date{}

\begin{document}
\maketitle

\begin{abstract}
\revisioncolor
Let $\ar_r(n,M_q)$ be the maximum number of colors in an edge-coloring
of the complete $r$-uniform hypergraph on $n$ vertices with no rainbow
matching of size $q$. For every fixed $r\ge3$, all sufficiently large
$n$ and every $3\le q<n/r$, we prove
$\ar_r(n,M_q)=\ex_r(n,M_{q-1})+1$, where $\ex_r(n,M_{q-1})$ is the
Tur\'an number of a matching of size $q-1$. This settles the nonperfect
case of the \"Ozkahya--Young conjecture in this range. We also determine
all extremal colorings. In each of them, deleting one color class
leaves a rainbow clique on $r(q-1)-1$ vertices or the rainbow family
of all edges meeting a fixed $(q-2)$-set. Our stability theorem shows
that the complement of one of these two constructions remains
monochromatic when the number of colors falls short of the maximum
by at most $\eta_r\binom{n-1}{r-1}$, for some $\eta_r>0$.
The order of this deficit is best possible. For $n=rq$ we prove
a corresponding stability result in terms of the intersections of
edges with an $(r+1)$-set.
\end{abstract}

\noindent\textbf{Keywords}\quad
Anti-Ramsey number; Rainbow matching; Uniform hypergraph; Stability

\smallskip
\noindent\textbf{MSC 2020}\quad 05C55, 05C65, 05C70

\setstretch{1.17}
\setlength{\parindent}{17pt}
\setlength{\jot}{4pt}

\section{Introduction}\label{s1}
\begingroup
\revisioncolor
Let $\Kn$ be the complete $r$-uniform hypergraph on $n$ vertices.
A family of edges is \emph{rainbow} if its edges have distinct colors.
A matching $M_q$ consists of $q$ pairwise disjoint edges and is
\emph{perfect} if they cover every vertex. For $q\ge2$ and $n\ge rq$,
let $\ar_r(n,M_q)$ denote
the maximum number of colors in an edge-coloring of $\Kn$ with no
rainbow $M_q$. We write $\ex_r(n,M_q)$ for the maximum number of edges
in an $n$-vertex $r$-uniform hypergraph containing no $M_q$.

A simple way to avoid a rainbow $M_q$ is to choose an $M_{q-1}$-free
hypergraph, give its edges distinct colors and use one new color on
all remaining edges. Every $M_q$ then contains at least two edges
of the new color. Conversely, selecting one edge of each color from
any coloring with no rainbow $M_q$ gives an $M_q$-free hypergraph.
These observations yield
\begin{equation}\label{eq:basic}
 \ex_r(n,M_{q-1})+1\le\ar_r(n,M_q)\le\ex_r(n,M_q).
\end{equation}
The selected edges may still contain an $M_{q-1}$. A way to prove
that the lower bound is sharp is to show that deleting one color
class from an extremal coloring destroys every $M_{q-1}$.

Erd\H{o}s, Simonovits and S\'os~\cite{ESS} introduced the anti-Ramsey
problem for graphs. For matchings in complete graphs, see
Schiermeyer~\cite{Sch}, Chen, Li and Tu~\cite{CLT}, and Haas and
Young~\cite{HY}. In the hypergraph setting, \"Ozkahya and Young
proposed the following formula for nonperfect matchings. We use the
maximum number of colors avoiding a rainbow matching throughout.
The minimum number forcing one, used in~\cite{FK,GLP,OY}, is one larger.

\Needspace{5\baselineskip}
\begin{conjecture}[{\"Ozkahya and Young~\cite{OY}, nonperfect case}]\label{con:oy}
For all integers $r,q\ge3$ and $n>rq$,
\[
 \ar_r(n,M_q)=\ex_r(n,M_{q-1})+1.
\]
\end{conjecture}

Frankl and Kupavskii~\cite{FK} proved Conjecture~\ref{con:oy} for
$n\ge rq+(q-1)(r-1)$. For $r=3$, Guo, Lu and Peng~\cite{GLP} proved
the formula for $3q<n<5q-2$ when $n$ is sufficiently large. They
also showed that at $n=3q$ the difference
$\ar_3(n,M_q)-\ex_3(n,M_{q-1})$ is four for large $q$. Thus a
single uncovered vertex can change the answer. For complete partite
hypergraphs, Jin~\cite{Jin} treated the tripartite $3$-uniform case,
and Xue, Shan and Kang~\cite{XSK} determined the number and the
extremal colorings in the $r$-partite $r$-uniform setting.

To describe the extremal colorings of $\Kn$, we need the two
constructions in the Erd\H{o}s matching problem~\cite{E}.
We abbreviate an $r$-uniform hypergraph to an \emph{$r$-graph} and
write $e(G)=|E(G)|$. Let $s\ge1$ and $n\ge r(s+1)$. For sets
$U,S\subseteq V(\Kn)$ of sizes $r(s+1)-1$ and $s$, respectively,
define two spanning $r$-graphs by
\[
 E(\DD(U))=\{e\in E(\Kn):e\subseteq U\},\qquad
 E(\HH(S))=\{e\in E(\Kn):e\cap S\ne\emptyset\}.
\]
The first is a clique together with isolated vertices. The second
consists of all edges meeting a fixed cover. Each has matching number
$s$, so $\ex_r(n,M_{s+1})\ge f_r(n,s)$, where
\begin{equation}\label{eq:fr}
 f_r(n,s)=\max\left\{\binom{r(s+1)-1}{r},
                       \binom nr-\binom{n-s}{r}\right\}.
\end{equation}

Erd\H{o}s~\cite{E} conjectured equality for all $n\ge r(s+1)$.
The graph case follows from the theorem of Erd\H{o}s and
Gallai~\cite{EG}. Frankl~\cite{Frankl} proved the conjecture for
$r=3$, and Hou, Hu and Liu~\cite{HHL} proved it for $r=4$ and
$s\ge6004$. For fixed $r$ and large $s$, Cao, Liu and Zhang~\cite{CLZ}
proved that the covering construction is extremal for $n\ge(r+1)s$.
In a recent preprint, Chi, Sun and Wang~\cite[Theorem~1.1]{CSW} proved
the conjecture for fixed $r\ge3$ and sufficiently large $s$ throughout the
range $n\ge r(s+1)$. We use their stability result to treat values
of $n$ for which the two constructions have nearly the same size.

Taking $s=q-2$ gives two explicit colorings from the lower bound
in~\eqref{eq:basic}. In particular,
\begin{equation}\label{eq:lower}
 \ar_r(n,M_q)\ge\ex_r(n,M_{q-1})+1\ge f_r(n,q-2)+1.
\end{equation}
Our first result shows that equality holds throughout this chain
whenever $q$ is sufficiently large and $n>rq$.

\Needspace{8\baselineskip}
\begin{theorem}\label{th:main}
For every fixed $r\ge3$ there exists $q_0=q_0(r)$ such that, for all
$q\ge q_0$ and $n>rq$,
\begin{equation}\label{eq:main}
\begin{aligned}
 \ar_r(n,M_q)&=\ex_r(n,M_{q-1})+1\\
 &=\max\left\{\binom{r(q-1)-1}{r},
              \binom nr-\binom{n-q+2}{r}\right\}+1.
\end{aligned}
\end{equation}
\end{theorem}

For the finitely many $q$ with $3\le q<q_0(r)$, the bound
$n\ge rq+(q-1)(r-1)$ holds uniformly once $n$ is large enough.
Theorem~\ref{th:main} and the result of Frankl and
Kupavskii~\cite{FK} therefore give the following uniform form of
Conjecture~\ref{con:oy}.

\Needspace{5\baselineskip}
\begin{corollary}\label{cor:main}
For every fixed $r\ge3$ there exists $n_0=n_0(r)$ such that
$\ar_r(n,M_q)=\ex_r(n,M_{q-1})+1$ for every $n\ge n_0$ and
$3\le q<n/r$.
\end{corollary}

For $r\ge4$, Corollary~\ref{cor:main} covers the full interval
\[
 rq<n<rq+(q-1)(r-1)
\]
below the Frankl--Kupavskii range for all sufficiently large $n$.
For large $q$, the two constructions exchange roles within this
interval as $n$ increases. Formula~\eqref{eq:main} identifies the exact value even
when their sizes coincide.

When $n$ is just above $rq$, the clique is larger than the covering
construction. Indeed, as shown at the start of
Subsection~\ref{sec:near}, there is a constant $\eps_r>0$ such that
for large $q$ and $rq<n\le rq+\eps_r q$, the answer is
$\binom{r(q-1)-1}{r}+1$. This settles the nonperfect part of
Problem~1 in Kam\v{c}ev and Tukara~\cite{KT}. In independent work,
Janji\'c, Kam\v{c}ev and Tukara~\cite[Section~3]{JKT} discuss this
near-perfect range and give a related two-color argument in their
Proposition~3.5.

Call a coloring \emph{extremal for $M_q$} if it uses $\ar_r(n,M_q)$
colors and contains no rainbow $M_q$. We next show that the construction
giving~\eqref{eq:lower} accounts for every extremal coloring.

\Needspace{6\baselineskip}
\begin{theorem}\label{thm:matching-extremal}
For every fixed $r\ge3$ there exists $n_1=n_1(r)$ such that the following
holds for all $n\ge n_1$ and $3\le q<n/r$. Put $s=q-2$. An edge-coloring
of $\Kn$ is extremal for $M_q$ if and only if deleting all edges of
some color leaves a rainbow $r$-graph of the form $\DD(U)$ or $\HH(S)$
with exactly $f_r(n,s)$ edges.
\end{theorem}

At equality, each edge of the chosen construction has a color used
nowhere else. How many colors can be lost before the common color
outside the construction disappears? Zhang and Lu~\cite{ZL} studied
this stability question for graphs. For $r\ge3$, we obtain a uniform
bound even when the two terms in~\eqref{eq:fr} are close. In that
range the construction supplied by stability may be the smaller one.

For a coloring $c$, write $p(c)$ for the number of colors it uses
and put $B_n=\binom{n-1}{r-1}$. To state the conclusion when $n=rq$,
call a coloring $f$ of the nonempty proper subsets of a set $W$
\emph{admissible} if every partition of $W$ into at least two nonempty
parts has two parts of the same color.

\Needspace{12\baselineskip}
\begin{theorem}\label{th:stability}
For every fixed $r\ge3$ there are constants $\eta_r>0$ and $n_*(r)$
such that the following holds for $n\ge n_*(r)$ and $3\le q\le n/r$.
Put $s=q-2$. Suppose that an edge-coloring $c$ of $\Kn$ contains no
rainbow $M_q$ and satisfies
\(
 p(c)\ge f_r(n,s)-\eta_r B_n.
\)
\begin{enumerate}[label=\textup{(\roman*)}]
\item\label{it:nonperfect} If $n>rq$, there exists $F=\DD(U)$ or
$F=\HH(S)$ such that all edges outside $F$ have a common color.
\item\label{it:perfect} If $n=rq$, there exist an $(r+1)$-set $W$ and
an admissible coloring $f$ on $W$ such that $c(e)=f(e\cap W)$ for
every edge $e$ meeting $W$.
\end{enumerate}
\end{theorem}

The distinction between the two cases is already visible at $n=rq+1$.
There are then $r+2$ vertices outside the candidate clique. Two colors
on edges meeting these vertices yield two disjoint edges of different
colors that cover at least $r+1$ of them. At $n=rq$ there are only
$r+1$ vertices outside the clique. Complementary intersections with
this set force equal colors, leading to the trace condition in
Theorem~\ref{th:stability}\ref{it:perfect}. A related observation
appears in~\cite[Claim~3.4]{JKT}. The example at the end of
Subsection~\ref{sec:matching-extremal} shows that the order
$B_n=\Theta_r(n^{r-1})$ of the deficit is best possible in both cases.

\smallskip
\noindent\textbf{Proof strategy.}
In view of the lower bound in~\eqref{eq:lower},
Theorems~\ref{th:main} and~\ref{thm:matching-extremal}
follow from Theorem~\ref{th:stability}\ref{it:nonperfect}
by a simple counting argument.
We now outline the proof of Theorem~\ref{th:stability}. Choose one edge of each color to obtain a rainbow $r$-graph $G$.
A matching of size $q$ leaves $a=n-rq$ vertices uncovered. The
number $a$ determines how we extend a short rainbow matching.

When $0\le a\le\eps_r q$, let $W$ be the set of vertices of low degree
in $G$. We show that a short rainbow matching leaving at most $a$
vertices of $W$ uncovered can be extended to a rainbow $M_q$.
Comparing the degree sum on $W$ with the number of edges of the
candidate clique then forces $|W|=a+r+1$. This gives both conclusions
of Theorem~\ref{th:stability} in this range without using the estimates
of Chi, Sun and Wang.

When $a>\eps_r q$, we remove a maximal collection of pairwise
edge-disjoint $(q-1)$-matchings from $G$. No $r$-set can be missed
by two of these matchings, since its color would have to occur in
both. Hence the collection has bounded size and we remove only
$O_r(q)$ edges. The remaining graph has matching number at most
$q-2$. We combine a count of missing edges with the stability
result of Chi, Sun and Wang~\cite[Proposition~5.3]{CSW} to show that
this graph is contained in a clique or a covering construction.
Two colors outside that construction would give a rainbow pair
that extends to a rainbow $M_q$.

Section~\ref{sec:pre} records the matching results needed in the
proof. Section~\ref{sec:upper} proves the stability theorem in the
two ranges above and derives the exact formula and the characterization
of extremal colorings for $n>rq$. Section~\ref{sec:concluding}
discusses the partition problem that arises when $n=rq$.
\par\endgroup

\section{Preliminaries}\label{sec:pre}
An $\ell$-set is a set of $\ell$ elements. For $X\subseteq V(G)$,
let $G[X]$ be the $r$-graph induced by $X$ and put
$G-X=G[V(G)\setminus X]$.
For a matching $M$, let $V(M)$ denote the union of its edges.
We write $d_G(v)$ for the degree of $v$ in $G$, and $\delta(G)$ and
$\Delta(G)$ for the minimum and maximum degrees, respectively.
The matching number $\nu(G)$ is the maximum size of a matching in $G$.
A vertex cover of $G$ is a set of vertices that intersects every edge
of $G$, and $\tau(G)$ denotes the minimum size of a vertex cover.

For an edge-coloring $c$ of $\Kn$ and a matching $M$ in $\Kn$, write
$c(M)=\{c(e):e\in M\}$. A \emph{representing $r$-graph} for $c$ is
a spanning subgraph of $\Kn$ containing exactly one edge of each
color used by $c$. In particular, every matching in a representing
$r$-graph is rainbow.

We first recall an upper bound on the number of edges in an $r$-graph and two
sufficient conditions for a perfect matching.
\Needspace{4\baselineskip}
\begin{lemma}[{\cite[Theorem~1]{BDE}}]\label{le:bde}
Let $r\ge3$ and $b\ge1$. If an $r$-graph $G$ on $n>2r^3b$ vertices satisfies
$\nu(G)\le b<\tau(G)$, then
\begin{equation}\label{eq:bde}
 e(G)\le\binom nr-\binom{n-b}{r}-\binom{n-b-r}{r-1}+1 .
\end{equation}
\end{lemma}

\Needspace{4\baselineskip}
\begin{lemma}[{\cite[Theorem~3]{DH}}]\label{le:dh}
Let $r\ge2$ and $r\mid n$. If an $r$-graph $G$ on $n\ge r$ vertices satisfies
$\delta(G)>(1-\frac1r)\dn$, then $G$ has a perfect matching.
\end{lemma}

The following lemma is an immediate consequence of Baranyai's theorem~\cite{Bar}.
Indeed, the edges of $\Kn$ split into $B_n$ perfect matchings if $r\mid n$. Each missing edge destroys only one of these matchings.
\begin{lemma}[\cite{Bar}]\label{le:bar}
Let $r\ge2$ and $r\mid n$. If an $r$-graph $G$ on $n\ge r$ vertices satisfies
$e(G)>\binom nr-\dn$, then $G$ has a perfect matching.
\end{lemma}

We compare the two constructions in~\eqref{eq:fr} to identify
the threshold $\rho_r$ for $n/s$ in the stability result below.

Fix $r\ge3$. If $n/s\to x$ as $s\to\infty$, then
\[
 \frac{e(\HH(S))}{e(\DD(U))}
 =\frac{\binom nr-\binom{n-s}r}{\binom{r(s+1)-1}r}
 \longrightarrow\frac{x^r-(x-1)^r}{r^r}.
\]
The two constructions therefore have asymptotically the same number
of edges precisely when $x^r-(x-1)^r=r^r$. Let $\rho_r$ denote the
unique solution of this equation greater than $r$. In the notation
of Chi, Sun and Wang~\cite{CSW}, we have $\rho_r=\beta_r^{-1}$.

The function $x^r-(x-1)^r$ is continuous and strictly increasing
for $x>1$. At $x=r$ its value is less than $r^r$, while the binomial
theorem gives
\[
 \left(r+\tfrac12\right)^r-\left(r-\tfrac12\right)^r
 \ge r^r+\tfrac14\binom r3 r^{r-3}>r^r .
\]
It follows that
\begin{equation}\label{eq:rho}
 r<\rho_r<r+\tfrac12.
\end{equation}
For sufficiently large $s$, $\DD(U)$ has more edges if
$x<\rho_r$, and $\HH(S)$ has more edges if $x>\rho_r$.

For sets $A$ and $B$, we write
$A\cdiff B=(A\setminus B)\cup(B\setminus A)$ for their symmetric
difference.
\Needspace{4\baselineskip}
\begin{lemma}[{\cite[Proposition~5.3]{CSW}}]\label{le:stab}
Fix an integer $r\ge3$ and a real number $L>r$. For every $\eps,\zeta>0$, there
exist $\delta=\delta(r,L,\eps,\zeta)>0$ and an integer $s_0=s_0(r,L,\eps,\zeta)$
such that the following holds. Let $n$ and $s$ be integers with $s\ge s_0$ and
$r(s+1)\le n\le Ls$. If $G$ is an $r$-graph on $n$ vertices satisfying
\(
 \nu(G)\le s \text{ and } e(G)\ge f_r(n,s)-\delta n^r,
\)
then the following hold.
\begin{enumerate}[label=\textup{(\roman*)}]
\item\label{it:stab-cover} If $n\ge(\rho_r+\zeta)s$, then there is an $s$-set $S\subseteq V(G)$ such
that $|E(G)\cdiff E(\HH(S))|\le\eps n^r$.
\item\label{it:stab-clique} If $n\le(\rho_r-\zeta)s$, then there is a set $U\subseteq V(G)$ of size
$r(s+1)-1$ such that $|E(G)\cdiff E(\DD(U))|\le\eps n^r$.
\item\label{it:stab-either} If $(\rho_r-\zeta)s<n<(\rho_r+\zeta)s$, then either there is an $s$-set
$S\subseteq V(G)$ such that $|E(G)\cdiff E(\HH(S))|\le\eps n^r$, or there is a
set $U\subseteq V(G)$ of size $r(s+1)-1$ such that
$|E(G)\cdiff E(\DD(U))|\le\eps n^r$.
\end{enumerate}
\end{lemma}

\section{Stability and extremal colorings}\label{sec:upper}

Throughout this section we put $a=n-rq$ and $s=q-2$.
Thus a matching of size $q$ leaves $a$ vertices uncovered, and
the clique in~\eqref{eq:fr} has $r(s+1)-1=r(q-1)-1$ vertices.

\subsection{\texorpdfstring{The range $0\le a\le\eps_r q$}{The range near a perfect matching}}\label{sec:near}
By~\eqref{eq:rho}, choose $\eps_r>0$ with $r+\eps_r<\rho_r$.
For fixed $q$, $e(\HH(S))$ increases with $n$, while $e(\DD(U))$
is independent of $n$. At $n=rq+\lfloor\eps_r q\rfloor$, we have
$n/s\to r+\eps_r<\rho_r$ as $q\to\infty$. Hence the comparison
in Section~\ref{sec:pre} gives, for all sufficiently large $q$
and $0\le a\le\eps_r q$,
\[
 f_r(n,s)=e(\DD(U))=\binom{r(q-1)-1}{r}>e(\HH(S)).
\]
We first prove the following local form of Theorem~\ref{th:stability}.

\Needspace{4\baselineskip}
\begin{lemma}\label{le:near}
For every fixed $r\ge3$ there exists $\eps_r>0$ such that the following
holds for sufficiently large $q$, $n=rq+a$ and $0\le a\le\eps_r q$.
Suppose that an edge-coloring $c$ of $\Kn$ contains no rainbow $M_q$ and that
\[
 p(c)\ge\binom{r(q-1)-1}{r}-\tfrac18 B_n .
\]
There exists a set $W$ of size $a+r+1$ such that no rainbow matching
of size at most $|W|$ covers at least $r+1$ vertices of $W$.
If $a>0$, all edges meeting $W$ have a common color.
If $a=0$, the conclusion of Theorem~\ref{th:stability}\ref{it:perfect} holds.
\end{lemma}
We use three auxiliary lemmas. Lemma~\ref{le:dense} gives a
criterion for a perfect matching. Lemma~\ref{le:two} finds two
disjoint edges of different colors covering at least $r+1$ vertices
of a given set. Lemma~\ref{le:complete} extends a rainbow matching
without reusing any of its colors.

\Needspace{4\baselineskip}
\begin{lemma}\label{le:dense}
For every integer $r\ge3$ and every $\beta\in(0,1]$, there exist $\xi>0$ and a
positive integer $n_0$ such that the following holds. Let $G$ be an $r$-graph on
$n\ge n_0$ vertices with $r\mid n$. If $\delta(G)\ge\beta\dn$ and
$e(G)\ge(1-\xi)\binom nr$, then $G$ contains a perfect matching.
\end{lemma}
\begin{proof}
Take $n_0=2r$ and choose $\xi>0$ so that
\(
 2r^2\xi\le\tfrac12,\) and \(
  4r^2(r-1)\xi<\min\{\beta,1/(2r)\}.
\)
Let
\[
 Z=\left\{v\in V(G): d_G(v)<\left(1-\frac1{2r}\right)\dn\right\},\qquad z=|Z|.
\]
Since $d_G(v)\le\dn$ for every $v\in V(G)$ and $\sum_{v\in V(G)}d_G(v)=re(G)$, we have
\[
\begin{aligned}
 \frac z{2r}\dn&\le\sum_{v\in Z}\left(\dn-d_G(v)\right)
 \le\sum_{v\in V(G)}\left(\dn-d_G(v)\right)\\
 &=n\dn-re(G)=r\left(\binom nr-e(G)\right)\le\xi n\dn .
\end{aligned}
\]
Thus $z\le2r\xi n$. Using $\cn=\frac{r-1}{n-1}\dn$ and $n/(n-1)\le2$, we obtain
\begin{equation}\label{eq:z}
 rz\le n/2,\qquad rz\cn<\min\{\beta,1/(2r)\}\dn .
\end{equation}
Indeed, $rz\le2r^2\xi n$ and
$rz(r-1)/(n-1)\le4r^2(r-1)\xi$.

Write $Z=\{v_1,\ldots,v_z\}$. We cover $Z$ by a matching $M$
with one vertex of $Z$ in each edge, taking $M=\emptyset$ if $z=0$.
At step $i$, choose an edge through $v_i$ avoiding the other $z-1$
vertices of $Z$ and the $(i-1)(r-1)$ vertices already used outside $Z$.
Each vertex to be avoided lies with $v_i$ in at most $\cn$ edges.
By~\eqref{eq:z}, the number of excluded edges is at most
\[
 \bigl(z-1+(i-1)(r-1)\bigr)\cn
 \le r(z-1)\cn<\beta\dn\le d_G(v_i).
\]
Thus an edge is available at every step, and $|M|=z$.

Put $G'=G-V(M)$ and $n'=n-rz$. Then $r\mid n'$ and
$n'\ge n/2\ge r$ by~\eqref{eq:z}. Since $M$ covers $Z$, every
$v\in V(G')$ lies outside $Z$. Moreover,
\[
 d_G(v)-d_{G'}(v)\le |V(M)|\cn=rz\cn .
\]
Hence
\[
\begin{aligned}
 d_{G'}(v)&\ge d_G(v)-rz\cn\ge\left(1-\frac1{2r}\right)\dn-rz\cn\\
 &>\left(1-\frac1r\right)\dn\ge\left(1-\frac1r\right)\binom{n'-1}{r-1}.
\end{aligned}
\]
Lemma~\ref{le:dh} gives a perfect matching $M'$ in $G'$, so $M\cup M'$ is a
perfect matching of $G$.
\end{proof}

\Needspace{4\baselineskip}
\begin{lemma}\label{le:two}
Let $r\ge2$, and let $U$ and $W$ partition $V(\Kn)$, with
$|U|\ge r-1$ and $|W|\ge r+2$. If an edge-coloring $c$ of $\Kn$
uses at least two colors on the edges that intersect $W$, then
there exist disjoint edges $e,f\in E(\Kn)$ such that
\[
 c(e)\ne c(f)\qquad\text{and}\qquad |(e\cup f)\cap W|\ge r+1.
\]
\end{lemma}
\begin{proof}
Suppose to the contrary that any two disjoint edges whose union
contains at least $r+1$ vertices of $W$ have the same color.
Call an edge that contains exactly one vertex of $W$ a $1$-edge.
Given any two $1$-edges, at most two vertices of $W$ lie in their
union. Since $|W|\ge r+2$, there is an edge contained in $W$ and
disjoint from both. Its union with either $1$-edge covers exactly
$r+1$ vertices of $W$. Thus all $1$-edges have the same color.

By hypothesis, some edge intersecting $W$ has a different color. Among all
such edges, choose $h$ for which $j=|h\cap W|$ is
smallest. Then $j\ge2$. Since $|h\cap U|=r-j\le r-2<|U|$,
we can form an edge $e$ by replacing a vertex of $h\cap W$ with
one from $U\setminus h$. Then
\[
 |e\cap W|=j-1,\qquad |(h\cup e)\cap W|=j,\qquad
 |(h\cup e)\cap U|=r-j+1.
\]
It follows that
\[
 |W\setminus(h\cup e)|\ge r+2-j,\qquad |U\setminus(h\cup e)|\ge(r-1)-(r-j+1)=j-2.
\]
Hence we can choose an edge $g$ disjoint from both $h$ and $e$ with $r+2-j$
vertices in $W$ and $j-2$ vertices in $U$. Since
\[
 |(h\cup g)\cap W|=r+2,\qquad |(e\cup g)\cap W|=r+1,
\]
our assumption gives $c(h)=c(g)=c(e)$. Thus $e$ has the same color as $h$ and
satisfies $1\le|e\cap W|=j-1<j$, contradicting the choice of $h$.
\end{proof}

The following lemma extends a rainbow matching by covering the
remaining prescribed vertices with edges of previously unused colors.
\Needspace{4\baselineskip}
\begin{lemma}\label{le:complete}
Fix $r\ge3$ and $0<\gamma\le1$. Let $\xi$ and $n_0$ be given
by Lemma~\ref{le:dense} with $\beta=\gamma/2$.
Let $G$ represent an edge-coloring $c$ of $\Kn$, and let $M$ be a
rainbow matching in $\Kn$. Take $X\subseteq V(G)\setminus V(M)$
with $|X|\ge n_0$ and $r\mid |X|$. If $d_G(v)\ge\gamma\dn$
for all $v\in X$ and
\[
 (n-|X|)\cn+|M|\le\frac{\gamma}{2}\dn,
 \qquad
 \binom nr-e(G)+|M|\le\xi\binom{|X|}{r},
\]
then $G[X]$ contains a rainbow perfect matching $M'$ with
$c(M')\cap c(M)=\emptyset$.
\end{lemma}
\begin{proof}
Let $F$ be obtained from $G[X]$ by deleting all edges whose colors belong to
$c(M)$. Since each color occurs on exactly one edge of $G$,
at most $|M|$ edges are deleted. For any $v\in X$ and $u\in V(G)\setminus X$, at most
$\cn$ edges of $G$ contain both $u$ and $v$. Hence
\[
d_F(v)
\ge d_G(v)-(n-|X|)\cn-|M|
\ge \frac{\gamma}{2}\dn
\ge \frac{\gamma}{2}\binom{|X|-1}{r-1}.
\]
At most $\binom{n}{r}-\binom{|X|}{r}$ edges of $G$ intersect $V(G)\setminus X$,
and at most $|M|$ edges were deleted
from $G[X]$ to obtain $F$. Hence
\[
\binom{|X|}{r}-e(F)
\le \binom{n}{r}-e(G)+|M|
\le \xi\binom{|X|}{r}.
\]
Lemma~\ref{le:dense} with $\beta=\gamma/2$ now gives a perfect
matching $M'$ in $F$. Its edges have distinct colors because
$F\subseteq G$, and none of these colors belongs to $c(M)$.
\end{proof}

\Needspace{4\baselineskip}
\begin{proof}[\normalfont\bfseries Proof of Lemma~\ref{le:near}]
Fix $r\ge3$ and put $\gamma=1/(16(r+2))$. Let $\xi>0$ and $n_0$ be given by
Lemma~\ref{le:dense} with $\beta=\gamma/2$.
Write $\ell=r(q-1)-1$ and take a representing $r$-graph $G$ of $c$.
Since $n-\ell=a+r+1$, Pascal's identity gives
\begin{equation}\label{eq:missing-total}
 \binom nr-e(G)\le \binom nr-\binom{\ell}{r}+\tfrac18 B_n
 \le (a+r+2)B_n .
\end{equation}
Put
\[
 W=\{v:d_G(v)<\gamma B_n\},\qquad U=V(G)\setminus W,\qquad w=|W|.
\]
Counting degree deficits, we obtain
\[
 w(1-\gamma)B_n
 \le \sum_{v\in V(G)}(B_n-d_G(v))
 =r\left(\binom nr-e(G)\right)
 \le r(a+r+2)B_n .
\]
Consequently
\begin{equation}\label{eq:b-bound}
 w\le 2r(a+r+2),\qquad a+rw\le(1+2r^2)(a+r+2).
\end{equation}
Shrink $\eps_r$ and then increase the lower bound on $q$ so that
\begin{equation}\label{eq:pars}
 \frac{r(a+rw)}{n-1}\le\gamma/2,\qquad
 \frac{6r(a+r+2)}n\le\xi,\qquad n/2\ge\max\{n_0,2r\}.
\end{equation}
These choices are uniform by~\eqref{eq:b-bound}, $n\ge rq$ and
$a\le\eps_r q$. In particular $|U|\ge n/2$.

\begin{claim}\label{cl:w}
Every rainbow matching of size at most $w$ leaves at least $a+1$
vertices of $W$ uncovered.
\end{claim}
\begin{proof}[\normalfont\bfseries Proof of Claim~\ref{cl:w}]
Suppose a rainbow matching $M$ of size $m\le w$ leaves at most $a$
vertices of $W$ uncovered. There are at least $n-rm-a=r(q-m)$
vertices of $U$ outside $V(M)$. Choose this many to form a set $X$.
Then $n-|X|=a+rm\le a+rw$ and $|X|\ge n/2\ge n_0$.
Each vertex of $X$ has degree at least $\gamma B_n$ in $G$.
Since $m\le n-|X|$ and $B_n\ge n-1$ for large $n$,
\[
 (n-|X|)\cn+m
 \le \frac{r(n-|X|)}{n-1}B_n\le(\gamma/2)B_n.
\]
Also $\binom{|X|}{r}\ge\binom nr-(n-|X|)B_n\ge\tfrac12\binom nr$.
By~\eqref{eq:missing-total}--\eqref{eq:pars} and $B_n\ge r$,
\[
 \binom nr-e(G)+m\le (a+r+2)(B_n+2r)
 \le 3(a+r+2)B_n\le\xi\binom{|X|}{r}.
\]
Lemma~\ref{le:complete} now gives a rainbow perfect matching on $X$
avoiding the colors of $M$. Its union with $M$ is a rainbow $M_q$.
\end{proof}

Put $\mu=w-a$. The empty matching excludes $\mu\le0$.
If $1\le \mu\le r$, one edge containing $\mu$ vertices of $W$ contradicts
Claim~\ref{cl:w}. We next exclude $\mu\ge r+2$.

Suppose fewer than $\mu$ vertices of $W$ have degree greater than
$r\mu\cn$. Since $wr(r-1)/(n-1)\le\gamma$ by~\eqref{eq:pars},
\[
 e(G)-e(G[U])\le\sum_{v\in W}d_G(v)
 \le(\mu-1)\gamma B_n+wr\mu\cn\le 2\mu\gamma B_n .
\]
But $\binom{n-w}{r-1}\ge B_n-w\cn\ge B_n/2$, and
$\ell-(n-w)=\mu-r-1\ge \mu/(r+2)$. Therefore
\[
\begin{aligned}
 e(G)-e(G[U])
 &\ge \binom\ell r-\binom{n-w}r-\tfrac18 B_n\\
 &\ge \left(\frac{\mu}{2(r+2)}-\frac18\right)B_n
 \ge \frac{\mu}{4(r+2)}B_n>2\mu\gamma B_n .
\end{aligned}
\]
Hence there are $\mu$ such vertices. Cover them successively by disjoint
edges of $G$, each avoiding the other designated vertices. At step $i$
we avoid at most $(\mu-1)+(i-1)(r-1)\le r(\mu-1)$ vertices, excluding
fewer than $r\mu\cn$ edges through the current vertex. This produces
a rainbow matching of size $\mu\le w$ covering at least $w-a$ vertices
of $W$, contrary to Claim~\ref{cl:w}.

We have proved $w=a+r+1$. If $a>0$ and the edges meeting $W$ have
at least two colors, Lemma~\ref{le:two} gives two disjoint edges of
different colors covering at least $r+1$ vertices of $W$, contradicting
the claim. This proves the assertion for $a>0$.

Now let $a=0$. No rainbow matching covers $W$, since deleting its edges
disjoint from $W$ would give such a matching of size at most $w$.
For $\emptyset\ne A\subsetneq W$ and two edges $e_1,e_2$ with
$e_1\cap W=e_2\cap W=A$, choose a set $Y\subseteq U\setminus(e_1\cup e_2)$
of size $|A|-1$. This is possible for large $q$. The edge
$g=(W\setminus A)\cup Y$ is disjoint from both edges.
Each of $\{e_1,g\}$ and $\{e_2,g\}$ covers $W$, so
$c(e_1)=c(g)=c(e_2)$. Thus $f(A)=c(e_1)$ is well defined.
Every such trace occurs since $|U|\ge r-1$.

If $A_1,\ldots,A_t$ were a rainbow partition of $W$ with $t\ge2$,
we could extend the parts to disjoint edges by adding disjoint subsets
of $U$. Indeed, $t\le r+1\le q$ and
\[
 \sum_{i=1}^t(r-|A_i|)=rt-(r+1)\le rq-(r+1)=|U|.
\]
This would give a rainbow matching covering $W$. Hence $f$ is admissible.
\end{proof}

\subsection{\texorpdfstring{The range $a>\eps_r q$}{The range away from a perfect matching}}\label{sec:far}
In this range either of the two constructions in~\eqref{eq:fr}
may attain $f_r(n,s)$.
\Needspace{4\baselineskip}
\begin{lemma}\label{le:far}
Fix $r\ge3$ and choose $\eps_r$ as in Lemma~\ref{le:near}.
There is a constant $\eta_r\in(0,1/8]$ such that for all sufficiently large
$n$ and $3\le q<n/r$ with $a>\eps_r q$, the hypotheses of
Theorem~\ref{th:stability} imply its conclusion~\ref{it:nonperfect}.
\end{lemma}

Guo and Lu~\cite{GL} gave a sharp stability result near the perfect
matching threshold. For large $s$ and $n/s$ close to $\rho_r$,
Chi, Sun and Wang~\cite[Lemmas~5.6 and~5.8]{CSW} obtained sharp
edge bounds for families close to the covering and clique
constructions, respectively. We need a containment result for
the full range $n\ge r(s+1)$. We show that if $\nu(G)\le s$ and
the deficit from $f_r(n,s)$ is at most $B_n/(8r)$, then one of
the two constructions contains every edge of $G$.

\Needspace{4\baselineskip}
\begin{lemma}\label{le:contain}
For every fixed $r\ge3$ there is an $n_2(r)$ such that the following
holds whenever $n\ge n_2(r)$ and $1\le s\le n/r-1$.
Let $G$ be an $r$-graph on $n$ vertices with
\begin{equation}\label{eq:almost}
 \nu(G)\le s,\qquad e(G)\ge f_r(n,s)-\frac{B_n}{8r}.
\end{equation}
Then one of the following holds.
\begin{enumerate}[label=\textup{(\roman*)}]
\item $G\subseteq\DD(U)$ for some set $U$ of size $r(s+1)-1$.
\item $G\subseteq\HH(S)$ for some set $S$ of size $s$.
\end{enumerate}
\end{lemma}

\begin{proof}
Suppose otherwise. For some fixed $r\ge3$, take a sequence
of counterexamples $G_j$ on $n_j\ge r(s_j+1)$ vertices with
$n_j\to\infty$ and $s_j\ge1$. We will deduce $s_j\to\infty$.
Put $\ell_j=r(s_j+1)-1$. Among the $\ell_j$-sets in $V(G_j)$,
choose $U_j$ minimizing
$|E(G_j)\cdiff E(D^r_{n_j,s_j}(U_j))|$.

We suppress the subscript $j$ and take all limits as $j\to\infty$.
By assumption, no $\ell$-set contains all the edges of $G$, and
$\tau(G)>s$. Our first claim bounds $n/s$ and shows that $G$ is
close to the clique on $U$.

\Needspace{5\baselineskip}
\begin{claim}\label{cl:approx}
For all sufficiently large $j$, $n<(r+\frac12)s$. Moreover,
$|E(G)\cdiff E(\DD(U))|=o(s^r)$.
\end{claim}
\begin{proof}[\normalfont\bfseries Proof of Claim~\ref{cl:approx}]
Since $s\le n/r-1$, the union bound on $(r-1)$-sets meeting a
fixed $(s+r-1)$-set in an $(n-1)$-set gives, uniformly in $s$,
\[
 \binom{n-s-r}{r-1}
 \ge B_n-(s+r-1)\cn
 =\left(1-\frac{(s+r-1)(r-1)}{n-1}\right)B_n
 \ge\frac{B_n}{2r}
\]
for large $n$. In particular $\binom{n-s-r}{r-1}-1>B_n/(8r)$.
By~\eqref{eq:almost} and
$f_r(n,s)\ge\binom{n}{r}-\binom{n-s}{r}$, we obtain
\begin{equation}\label{eq:excess}
 e(G)>\binom nr-\binom{n-s}r-\binom{n-s-r}{r-1}+1 .
\end{equation}

We next bound $|E(\HH(S))\setminus E(G)|$ from below for every
$s$-set $S\subseteq V(G)$. Following the vertex-deletion argument
of Bollob\'as, Daykin and Erd\H{o}s~\cite[proof of Theorem~1]{BDE},
choose an
inclusion-maximal set $T\subseteq V(G)$ such that
$\nu(G-T)\le s-|T|$. The empty set satisfies this condition.
Put $F=G-T$, $N=n-|T|$ and $b=s-|T|$. Since every vertex cover
of $F$ together with $T$ covers $G$, we have
\[
 \nu(F)\le b<\tau(F).
\]
In particular $b\ge1$, since $b=0$ would give $\nu(F)=\tau(F)=0$.
As $N-b=n-s$, inequality~\eqref{eq:excess} gives
\[
 e(F)\ge e(G)-\binom nr+\binom Nr
 >\binom Nr-\binom{N-b}r-\binom{N-b-r}{r-1}+1.
\]
Lemma~\ref{le:bde} therefore implies $N\le2r^3b$. Hence
$n=N+|T|\le2r^3s$, so $s\to\infty$, and
$b\ge N/(2r^3)\ge(n-s)/(2r^3)$.

For each $v\in V(F)$, we have $\nu(F-\{v\})>b-1$ by maximality
of $T$, since otherwise $T\cup\{v\}$ would also satisfy the
defining inequality. Thus $\nu(F-\{v\})=b$. Fix a matching $M_v$
of size $b$ in $F-\{v\}$. Any $r$-set in $V(F)$ containing $v$
and disjoint from $V(M_v)$ is missing from $G$, since otherwise
we could extend $M_v$ to a matching of size $b+1$ in $F$.
There are $\binom{N-rb-1}{r-1}$ such sets. For any $s$-set $S$
we have $|S\setminus T|\ge b$. Summing over $v\in S\setminus T$
counts each missing edge at most $r$ times, so
\begin{equation}\label{eq:covergap}
 |E(\HH(S))\setminus E(G)|
 \ge \frac{b}{r}\binom{N-rb-1}{r-1}
 \ge \frac{n-s}{2r^4}\binom{n-rs-1}{r-1},
\end{equation}
where $N-rb=n-rs+(r-1)|T|$.

By~\eqref{eq:rho}, choose $\zeta>0$ so that
$r<\rho_r-\zeta<\rho_r+\zeta<r+\tfrac12$.
If $n\ge(\rho_r-\zeta)s$, then
$n-rs\ge(1-r/(\rho_r-\zeta))n$. Thus the last expression
in~\eqref{eq:covergap} is at least $cn^r$ for some
$c=c(r,\zeta)>0$ and all sufficiently large $n$ in this range.

Fix any $0<\eps<c$. Since $B_n/(8r)=o(n^r)$, we may apply
Lemma~\ref{le:stab} with $L=2r^3$ for all sufficiently large $j$.
By~\eqref{eq:covergap}, part~\ref{it:stab-cover} rules out
$n\ge(\rho_r+\zeta)s$, and the covering alternative in
part~\ref{it:stab-either} is also impossible. Hence
$n<(\rho_r+\zeta)s<(r+\tfrac12)s$. By
parts~\ref{it:stab-clique} and~\ref{it:stab-either} and the
choice of $U$, we have
\[
 |E(G)\cdiff E(\DD(U))|\le\eps n^r\le\eps(2r^3)^rs^r.
\]
Since $\eps$ can be arbitrarily small, this proves the claim.
\end{proof}

\Needspace{5\baselineskip}
\begin{claim}\label{cl:q}
Let $Q=\{v\in V(G):d_G(v)>\tfrac12\dn\}$. Then $|U\cap Q|=\ell-o(s)$.
\end{claim}
\begin{proof}[\normalfont\bfseries Proof of Claim~\ref{cl:q}]
By Claim~\ref{cl:approx}, $n-\ell<s/2$ for sufficiently large $j$.
Since $n-1\ge rs$, Pascal's identity gives
\begin{equation}\label{eq:degl}
\begin{aligned}
 \binom{\ell-1}{r-1}
 &=\dn-\sum_{i=\ell-1}^{n-2}\binom i{r-2}
 \ge\dn-(n-\ell)\cn\\
 &=\left(1-\frac{(r-1)(n-\ell)}{n-1}\right)\dn
 \ge\left(\frac12+\frac1{2r}\right)\dn .
\end{aligned}
\end{equation}
For $v\in U\setminus Q$, at most $d_G(v)\le\tfrac12\dn$ of the
$\binom{\ell-1}{r-1}$ edges of $\DD(U)$ containing $v$ belong to $G$.
Thus~\eqref{eq:degl} gives
\begin{equation}\label{eq:missingv}
 |\{e\in E(\DD(U))\setminus E(G):v\in e\}|
 \ge\binom{\ell-1}{r-1}-d_G(v)\ge\frac1{2r}\dn .
\end{equation}
Sum~\eqref{eq:missingv} over $v\in U\setminus Q$. Each edge in
$E(\DD(U))\setminus E(G)$ is counted at most $r$ times.
By Claim~\ref{cl:approx},
\[
 \frac{|U\setminus Q|}{2r}\dn
 \le r\,|E(\DD(U))\setminus E(G)|
 \le r\,|E(G)\cdiff E(\DD(U))|=o(s^r).
\]
Since $\dn=\Theta(s^{r-1})$, we have $|U\setminus Q|=o(s)$,
as required.
\end{proof}

\Needspace{5\baselineskip}
\begin{claim}\label{cl:qperfect}
Let $X\subseteq Q$ vary with $j$ so that $|Q\setminus X|=o(s)$ and
$r\mid|X|$. Then $G[X]$ has a perfect matching for all sufficiently
large $j$.
\end{claim}
\begin{proof}[\normalfont\bfseries Proof of Claim~\ref{cl:qperfect}]
By Claim~\ref{cl:q} and the assumption on $X$,
\[
 |U\cap X|=|U\cap Q|-|U\cap(Q\setminus X)|=\ell-o(s).
\]
Every vertex of $X\setminus U$ has degree greater than $\tfrac12\dn$.
Every edge incident with such a vertex lies in
$E(G)\setminus E(\DD(U))$ and contributes at most $r$ to the
sum of these degrees. Hence, by Claim~\ref{cl:approx},
\[
 \frac{|X\setminus U|}{2}\dn\le\sum_{v\in X\setminus U}d_G(v)
 \le r|E(G)\setminus E(\DD(U))|=o(s^r).
\]
It follows that $|X\setminus U|=o(s)$ and hence $|X|=\ell+o(s)$.

We check the two hypotheses of Lemma~\ref{le:dense} for $G[X]$.
First, all $r$-subsets of $U\cap X$ are edges of $\DD(U)$, so
\[
\begin{aligned}
 e(G[X])&\ge\binom{|U\cap X|}r-|E(\DD(U))\setminus E(G)|
 =\binom{|X|-|X\setminus U|}r-o(s^r)\\
 &=\binom{|X|}r-o(s^r)=(1-o(1))\binom{|X|}r .
\end{aligned}
\]
Second, for $v\in X$, at most $\dn-\binom{|X|-1}{r-1}$ edges
through $v$ intersect $V(G)\setminus X$. Since $X\subseteq Q$,
\[
 d_{G[X]}(v)\ge d_G(v)-\left(\dn-\binom{|X|-1}{r-1}\right)
 >\binom{|X|-1}{r-1}-\tfrac12\dn .
\]
As $|X|=\ell+o(s)$ and $r$ is fixed, we have
$\binom{|X|-1}{r-1}=(1+o(1))\binom{\ell-1}{r-1}$. Hence \eqref{eq:degl} gives
\[
 d_{G[X]}(v)\ge\left(\frac1{2r}-o(1)\right)\dn\ge\frac1{4r}\binom{|X|-1}{r-1}.
\]
Since $r\mid |X|$ and $|X|\to\infty$, Lemma~\ref{le:dense} with $\beta=1/(4r)$
gives a perfect matching in $G[X]$.
\end{proof}

Choose $X\subseteq Q$ with $r\mid|X|$ and $|Q\setminus X|<r$.
By Claim~\ref{cl:qperfect}, $G[X]$ has a perfect matching.
Since $\nu(G)\le s$, this gives $|X|\le rs$ and hence
$|Q|\le rs+r-1=\ell$. Claim~\ref{cl:q} now yields
$0\le\ell-|Q|\le\ell-|U\cap Q|=o(s)$.

Since $|Q|=\ell-o(s)$ and $r$ is fixed, we have
$\binom{|Q|-1}{r-1}=(1+o(1))\binom{\ell-1}{r-1}$. Thus \eqref{eq:degl} gives
\begin{equation}\label{eq:degq}
 \binom{|Q|-1}{r-1}\ge\left(\frac12+\frac1{4r}\right)\dn .
\end{equation}
Put $\kappa=\ell-|Q|$ and let $G'$ be the spanning subgraph of $G$
whose edges intersect $V(G)\setminus Q$. We bound the number of
these edges in terms of $\kappa$.
\Needspace{5\baselineskip}
\begin{claim}\label{cl:tail}
We have $\nu(G')\le \kappa$ and $e(G')\le\frac{\kappa}{2}\dn$.
\end{claim}
\begin{proof}[\normalfont\bfseries Proof of Claim~\ref{cl:tail}]
Suppose that $G'$ contains a matching $M$ of size $\kappa+1$.
Each edge of $M$ contains at most $r-1$ vertices of $Q$, so
\[
 |Q\setminus V(M)|\ge\ell-\kappa-(r-1)(\kappa+1)=r(s-\kappa)>0 .
\]
Choose $Y\subseteq Q\setminus V(M)$ with $|Y|=r(s-\kappa)$.
Since $\kappa=o(s)$, we have $|Q\setminus Y|=(r-1)(\kappa+1)=o(s)$.
By Claim~\ref{cl:qperfect}, $G[Y]$ has a perfect matching of size $s-\kappa$.
Together with $M$ this gives $s+1$ disjoint edges in $G$, a
contradiction. Thus $\nu(G')\le \kappa$.

To estimate $e(G')$, we first show that $d_{G'}(v)\le\frac12\dn$ for every
$v\in V(G)$. If $v\notin Q$, then $d_{G'}(v)\le d_G(v)\le\frac12\dn$. If
$v\in Q$, every edge of $G'$ containing $v$ also contains a vertex outside $Q$.
Thus, by \eqref{eq:degq},
\[
 d_{G'}(v)\le\dn-\binom{|Q|-1}{r-1}<\frac12\dn .
\]
Starting with $F_0=G'$, repeatedly delete a vertex whose current
degree exceeds $\frac{1}{2r}\dn$. Write $v_i$ for the vertex deleted
at step $i$ and $F_i=F_{i-1}-\{v_i\}$. If the process stops after
$t$ steps, then
\[
 F_t=G'-\{v_1,\ldots,v_t\},\qquad\Delta(F_t)\le\frac1{2r}\dn .
\]
Each deletion decreases the matching number by at least one.
To see this, fix $1\le i\le t$ and take a maximum matching $J_i$
in $F_i$. We have $|J_i|\le\nu(G')\le \kappa$. Since $\kappa=o(s)$ and
$n\ge r(s+1)$, the number of edges of $F_{i-1}$ containing $v_i$
and intersecting $V(J_i)$ is at most
\[
 r|J_i|\cn\le\frac{r(r-1)\kappa}{n-1}\dn<\frac1{2r}\dn<d_{F_{i-1}}(v_i).
\]
We may therefore add an edge through $v_i$ to $J_i$ in $F_{i-1}$.
Thus $\nu(F_{i-1})\ge\nu(F_i)+1$, and summing over the $t$ steps
gives $\nu(F_t)\le \kappa-t$.

Let $M^\circ$ be a maximum matching in $F_t$. Every edge of $F_t$ intersects
$V(M^\circ)$, since otherwise it could be added to $M^\circ$. Hence
\[
 e(F_t)\le\sum_{u\in V(M^\circ)}d_{F_t}(u)\le r\nu(F_t)\Delta(F_t)\le\frac{\kappa-t}{2}\dn .
\]
At step $i$, exactly $d_{F_{i-1}}(v_i)$ edges are deleted, and
$d_{F_{i-1}}(v_i)\le\Delta(G')\le\frac12\dn$. Therefore
\[
 e(G')=e(F_t)+\sum_{i=1}^t d_{F_{i-1}}(v_i)
 \le\frac{\kappa-t}{2}\dn+\frac t2\dn=\frac{\kappa}2\dn .\qedhere
\]
\end{proof}

If $\kappa=0$, Claim~\ref{cl:tail} gives $e(G')=0$ and hence
$G\subseteq\DD(Q)$ with $|Q|=\ell$, a contradiction.
We may therefore assume $\kappa\ge1$.

By Pascal's identity and~\eqref{eq:degq},
\begin{equation}\label{eq:deficit}
 \binom\ell r-\binom{|Q|}r=\sum_{i=|Q|}^{\ell-1}\binom i{r-1}
 \ge \kappa\binom{|Q|-1}{r-1}\ge \kappa\left(\frac12+\frac1{4r}\right)\dn .
\end{equation}
Since $e(G)=e(G[Q])+e(G')$ and $e(G[Q])\le\binom{|Q|}r$, Claim~\ref{cl:tail} and
\eqref{eq:deficit} give
\[
 e(G)\le\binom{|Q|}r+\frac{\kappa}2\dn\le\binom\ell r-\frac{\kappa}{4r}\dn .
\]
Since $\kappa\ge1$ and $f_r(n,s)\ge\binom\ell r$, this contradicts
\eqref{eq:almost}.
\end{proof}

\begin{proof}[\normalfont\bfseries Proof of Lemma~\ref{le:far}]
Choose an integer $T>(1+r/\eps_r)^r$. Put
\[
 \theta=\frac{\eps_r}{r+\eps_r},\qquad
 \eta_r=\frac14\min\left\{\frac1{8r},(4r^2)^{1-r},\theta^{r-1}\right\}.
\]
Since $r\ge3$ and $T$ is fixed, we can take $n$ large enough that
$Tn+2\le\eta_r B_n$. Let $G$ represent a coloring as in the lemma.
Thus $e(G)=p(c)\ge f_r(n,s)-\eta_r B_n$.
Choose a maximal family $P_1,\ldots,P_t$ of pairwise edge-disjoint
$(q-1)$-matchings in $G$. We allow $t=0$.

For each $i$, put $I_i=V(G)\setminus V(P_i)$. Then $|I_i|=a+r$.
Every $r$-set $e\subseteq I_i$ satisfies $c(e)\in c(P_i)$, since
otherwise $P_i\cup\{e\}$ would be a rainbow $M_q$.
The sets $c(P_i)$ are pairwise disjoint because the matchings are
edge-disjoint in the rainbow $r$-graph $G$. Thus each $r$-set lies
in at most one $I_i$. Counting these sets gives
$t\binom{a+r}{r}\le\binom nr$, and hence
\[
 t\le\frac{\binom nr}{\binom{a+r}{r}}
 =\prod_{j=0}^{r-1}\left(1+\frac{r(q-1)}{a+r-j}\right)
 <\left(1+\frac{r}{\eps_r}\right)^r<T,
\]
where we used $n=rq+a$ and $a>\eps_r q$.

Delete the edges of these matchings from $G$ to obtain $G_0$.
By maximality $\nu(G_0)\le s$, and
\[
 e(G_0)=e(G)-t(q-1)\ge f_r(n,s)-\eta_r B_n-Tn
 \ge f_r(n,s)-\frac{B_n}{8r}.
\]
If $\tau(G_0)\le s$, choose a covering $s$-set $S$ and put $F=\HH(S)$.
Otherwise Lemma~\ref{le:contain} gives $G_0\subseteq F=\DD(U)$.
In the latter case, the argument leading to~\eqref{eq:excess} in the
proof of Claim~\ref{cl:approx} applies to $G_0$. Since
$\nu(G_0)\le s<\tau(G_0)$, Lemma~\ref{le:bde} rules out $n>2r^3s$.
This distinction lets us handle bounded $q$ without any separate
large-$q$ hypothesis.

Suppose two colors occur on the edges outside $F$.
When $F=\DD(U)$, we have $|V(G)\setminus U|=a+r+1\ge r+2$.
Lemma~\ref{le:two} gives a rainbow matching $M^*$ of size two with
$|V(M^*)\cap U|\le r-1$.
When $F=\HH(S)$, take two differently colored edges outside $F$.
As $n-s\ge3r$ for large $n$, we can choose a third edge disjoint
from both and from $S$. Together with one of the first two, it gives
a rainbow matching $M^*$ of size two avoiding $S$.

Delete the representatives of the colors on $M^*$ from $G_0$ if present,
obtaining $G^*$. Since $G^*\subseteq F$ and $e(F)\le f_r(n,s)$, we have
\begin{equation}\label{eq:star-def}
 |E(F)\setminus E(G^*)|\le\eta_r B_n+Tn+2\le2\eta_r B_n .
\end{equation}

\smallskip
\noindent\emph{Clique case.}
Here $|U\setminus V(M^*)|\ge r(s+1)-1-(r-1)=rs$.
Take an $rs$-set $X\subseteq U\setminus V(M^*)$.
Because $rs\ge n/(2r^2)$, for large $n$ we have
\[
 \frac{\binom{rs-1}{r-1}}{B_n}
 =\prod_{i=1}^{r-1}\frac{rs-i}{n-i}
 \ge(4r^2)^{1-r}>2\eta_r .
\]
Fewer than $\binom{rs-1}{r-1}$ edges are missing on $X$
by~\eqref{eq:star-def}. Lemma~\ref{le:bar} gives a perfect matching
of size $s$ in $G^*[X]$.

\smallskip
\noindent\emph{Covering case.}
Put $X=V(G)\setminus(S\cup V(M^*))$, so $|X|=(r-1)s+a$.
Cover the vertices of $S$ successively, taking $r-1$ unused vertices
of $X$ for each. Even at the last step, at least $a+r-1$ vertices
remain available. Since $a>\theta n$, the number of candidate edges
through the current vertex is at least
\[
 \binom{a+r-1}{r-1}\ge\frac{a^{r-1}}{(r-1)!}
 >\theta^{r-1}B_n>2\eta_r B_n.
\]
Thus~\eqref{eq:star-def} guarantees a choice from $G^*$ at every step.

In either case the $s$ chosen edges and $M^*$ form a rainbow $M_q$.
This contradiction proves that all edges outside $F$ have one color.
\end{proof}

\subsection{Consequences of stability}\label{sec:matching-extremal}
\begin{proof}[\normalfont\bfseries Proof of Theorem~\ref{th:stability}]
Use $\eps_r$ from Lemma~\ref{le:near} and $\eta_r$ from
Lemma~\ref{le:far}. If $0\le a\le\eps_r q$, then
$q\ge n/(r+\eps_r)$ is sufficiently large and
$p(c)\ge\binom{r(q-1)-1}{r}-B_n/8$.
Lemma~\ref{le:near} applies. For $a>0$ the complement of $W$
has size $r(q-1)-1$ and gives the required clique.
For $a=0$ the admissible coloring is given by that same lemma.
If $a>\eps_r q$, use Lemma~\ref{le:far}.
\end{proof}

\begin{proof}[\normalfont\bfseries Proofs of Theorems~\ref{th:main} and~\ref{thm:matching-extremal}]
Let $n$ be sufficiently large and $3\le q<n/r$.
By~\eqref{eq:lower} an extremal coloring $c$ satisfies the hypothesis
of Theorem~\ref{th:stability}. Let $F$ be the construction given
by part~\ref{it:nonperfect}. Counting colors gives
\[
 f_r(n,s)+1\le\ex_r(n,M_{q-1})+1\le p(c)\le e(F)+1\le f_r(n,s)+1.
\]
All inequalities are equalities. This proves the numerical assertion
uniformly for large $n$, hence also for all $n>rq$ when $q$ is large.
Moreover, $e(F)=f_r(n,s)$ and its edges have distinct colors, each
used exactly once in $\Kn$. Conversely, deleting any color class
that leaves such a rainbow $F$ yields the construction
in~\eqref{eq:lower}, as $\nu(F)=q-2$. This proves the characterization.
\end{proof}

\smallskip
\noindent\textbf{The order of the deficit.}
To see why one cannot replace $\eta_r B_n$ by a function growing faster
than $B_n$, take $n=rq$ or $rq+1$ and let $q$ tend to infinity.
Choose $Z$ of size $r(q-2)-1$ and divide $Z$ into two nearly equal
sets $Z_1,Z_2$. Give the edges inside $Z$ distinct colors.
For all remaining edges use two new colors according to the parity
of $|e\cap Z_1|$. Since at most $q-3$ edges of any matching lie in
$Z$, this coloring contains no rainbow $M_q$.
The deficit from $f_r(n,q-2)$ is
\[
 \binom{r(q-1)-1}{r}-\binom{r(q-2)-1}{r}-2
 =(r+o(1))B_n,
\]
by Pascal's identity and the comparison preceding Lemma~\ref{le:near}.

For $n=rq+1$, any $(q-2)$-set leaves at least $r+1$ vertices of $Z$
uncovered, so two edges avoiding it have different colors.
For any candidate clique, fix a vertex $x$ outside it. If $x\in Z$,
two edges in $Z$ through $x$ differ in color. If $x\notin Z$, complete
$x$ using $r-1$ vertices of $Z$, choosing either zero or one from $Z_1$.
Thus neither alternative for $F$ works.
For $n=rq$, take any candidate $(r+1)$-set $W$ and $x\in W$.
The same two choices through $x$ can be made avoiding $W\setminus\{x\}$,
since both $Z_i$ have unbounded size. The two edges have trace
$\{x\}$ but different colors. Thus the conclusion of Theorem~\ref{th:stability}\ref{it:perfect} fails for this coloring.

\Needspace{12\baselineskip}
\section{Concluding remarks}\label{sec:concluding}
\begingroup
\revisioncolor
When $n=rq$, the nonempty intersections of the edges of a perfect
matching with an $(r+1)$-set $W$ partition $W$ into at least two
parts. Theorem~\ref{th:stability}\ref{it:perfect} shows that, for a
coloring satisfying its hypotheses, one can choose $W$ so that an
admissible coloring of its subsets determines the color of every
edge meeting $W$.

Let $\ar^*(t)$ denote the maximum number of colors in an admissible
coloring of the nonempty proper subsets of a $t$-element set.
In our convention for anti-Ramsey numbers, the reduction of
Janji\'c, Kam\v{c}ev and Tukara~\cite[Theorem~1.1]{JKT} gives
\[
 \ar_r(rq,M_q)=\binom{r(q-1)-1}{r}+\ar^*(r+1)
\]
for every fixed $r\ge3$ and all sufficiently large $q$.
Thus $\ar^*(r+1)$ measures exactly how many colors an extremal
coloring gains beyond the clique term.

For $m=\lceil t/2\rceil$, let $h(m)$ count the prime factors of $m$
with multiplicity, assigning weight one to $2$ and $3$ and weight two
to each prime at least five. Janji\'c, Kam\v{c}ev and Tukara
\cite[Question~6.1]{JKT} ask whether
\[
 \ar^*(t)\le \binom{t-1}{m}+h(m)
 \qquad\text{for every }t\ge5.
\]
Their construction~\cite[Theorem~1.2]{JKT} gives the reverse inequality.

We have pursued this question in depth in our ongoing work. Our estimates so far give us reason to
expect an affirmative answer to Question~6.1 for every $t\ge5$.
\par\endgroup

\Needspace{6\baselineskip}
\section*{Statements and declarations}

\noindent\textbf{Competing interests}\quad
The authors report no potential conflict of interest.

\smallskip
\noindent\textbf{Data availability}\quad
No external datasets were used in this study.

\newcommand{\doititle}[2]{\href{https://doi.org/#1}{#2}}
\newcommand{\arxivref}[1]{\href{https://arxiv.org/abs/#1}{\mbox{arXiv:#1}}}
\Needspace{8\baselineskip}

\end{document}